\documentclass{amsart}
\usepackage[T1]{fontenc}
\usepackage{amsmath,amssymb,amsthm}
\usepackage{tikz}
\usepackage{float}
\usepackage[bottom]{footmisc}
\definecolor{proofA}{HTML}{25659A}
\definecolor{proofB}{HTML}{A54B22}
\definecolor{proofC}{HTML}{377450}
\usepackage[hidelinks]{hyperref}
\hypersetup{pdftitle={Gr\"unbaum's Edge-Coloring Conjecture Fails in Every Orientable Genus at Least Three},pdfauthor={Austin Ulrigg}}
\newtheorem{mainthm}{Theorem}
\newtheoremstyle{grunbaumbreak}
  {\medskipamount}{\medskipamount}
  {\itshape}{}
  {\bfseries}{.}
  {\newline}{}

\theoremstyle{grunbaumbreak}
\newtheorem*{grunbaumconj}{Conjecture (Gr\"unbaum)}
\theoremstyle{plain}
\newtheorem{lemma}{Lemma}

\title[Gr\"unbaum's conjecture fails in every genus at least three]{Gr\"unbaum's Edge-Coloring Conjecture Fails in Every Orientable Genus at Least Three}
\author{Austin Ulrigg}
\address{University of Washington}
\email{austinul@uw.edu}
\begin{document}
\setlength{\abovedisplayskip}{8pt plus 2pt minus 2pt}
\setlength{\belowdisplayskip}{8pt plus 2pt minus 2pt}
\begin{abstract}
We disprove Gr\"unbaum's edge-coloring conjecture for the orientable surfaces of genera three and four. We construct a cubic graph on 54 vertices with a polyhedral embedding in genus three and no proper 3-edge-coloring. It is obtained by taking successive dot products of a
Blanu\v{s}a snark on 18 vertices with two copies of a 20-vertex snark. Replacing one vertex of this graph by the Heawood graph minus a vertex gives a 66-vertex counterexample in genus four, and repeating the replacement gives a counterexample on $54+12(g-3)$ vertices in every genus $g\geq 3$. We also describe further counterexamples, one on 64 vertices in genus three and one on 76 vertices in genus four. Kochol had earlier found counterexamples in every genus at least five, and genus two is now the only open case.
\end{abstract}
\maketitle

\section{Introduction}
In 1880, Tait \cite{tait} showed that the Four Color Problem is
equivalent to asking whether every bridgeless cubic planar graph
has a proper 3-edge-coloring. Such a coloring of a cubic graph is
called a \emph{Tait coloring}. In 1968, at the Third Waterloo
Conference on Combinatorics, Gr\"unbaum \cite{grunbaum} conjectured
that every triangulation of a closed orientable surface admits
an edge-coloring with three colors in which each face has an edge
of each color. Such a coloring is called a
\textit{Gr\"unbaum coloring}. The dual statement of Gr\"unbaum's
conjecture is that every cubic graph that arises as the dual of a
triangulation of a closed orientable surface has a Tait coloring.

A cellular embedding of a graph in a closed surface is called
\textit{polyhedral} if every facial boundary is a cycle and the
boundaries of any two distinct faces are either disjoint or
intersect in a single vertex or a single edge. The dual of a
triangulation is a cubic graph with a polyhedral embedding, and
conversely, the dual of a polyhedral embedding of a cubic graph
is a triangulation. Thus, Gr\"unbaum's conjecture can be stated
in the following equivalent form.

\begin{grunbaumconj}
Every cubic graph with a polyhedral embedding in a closed
orientable surface has a Tait coloring.
\end{grunbaumconj}

For the sphere, Gr\"unbaum's conjecture is equivalent to the
Four Color Theorem \cite{tait,appel1,appel2}. In this sense,
it is a conjectured generalization of the Four Color Theorem
to closed orientable surfaces.

We call bridgeless cubic graphs with no Tait coloring \textit{snarks}.
Since every edge in a polyhedral embedding lies on a facial cycle,
every graph admitting such an embedding is bridgeless. Thus, a
counterexample to Gr\"unbaum's conjecture is precisely a snark
admitting a polyhedral embedding in a closed orientable surface.

The smallest snark is the Petersen graph, which embeds in
the torus. In 1948, long before the term \textit{snark} was
introduced, Blanche Descartes
\cite{descartes}\footnote{On this occasion Blanche Descartes
was W.~T.~Tutte.} used the Petersen graph to construct a
snark on 210 vertices. They were later named by Martin Gardner \cite{gardner} after the elusive creature in Lewis Carroll's
\textit{The Hunting of the Snark}, due to the difficulty of finding such graphs, so now we all have to use the term snark.

The Petersen graph, however, does not have a polyhedral embedding
in any orientable surface \cite{mv}, so it is not a
counterexample to the torus case of Gr\"unbaum's conjecture.
Albertson, Alpert, Belcastro and Haas \cite{albertson} proved
the conjecture for every triangulation of the torus whose vertex
chromatic number is different from five. In 2017, Lawrencenko,
Vyalyi and Zgonnik \cite{law} noted that the remaining open cases
were five-chromatic triangulations of the torus and triangulations
of orientable surfaces of genera two, three and four. More
recently, Inoue, Kawarabayashi, Miyashita, Mohar and Sonobe
\cite{torus} proved the conjecture for the torus.

Outside of only the genus one case, Mohar and Vodopivec \cite[Theorem~6.1]{mv} proved that every cubic graph on at most 30 vertices with an orientable polyhedral embedding has a Tait coloring. They also ruled out such embeddings for several infinite families of snarks. In 2009, Kochol \cite{kochol} constructed infinitely many counterexamples on each orientable surface of genus at least five. Brinkmann, Tucker and Van Cleemput \cite[Section~3.1]{btv} computed that Kochol's 74-vertex example has minimum genus five and noted that it was not known whether a counterexample could have fewer than 74 vertices or admit a polyhedral embedding in genus less than five.

In this paper, we give counterexamples for genera three and four.

\begin{mainthm}\label{thm:main}
There exist cubic graphs $G_3$ on 54 vertices and $G_4$ on 66 vertices with polyhedral embeddings in the closed orientable surfaces of genera three and four, respectively. Neither graph has a Tait coloring.
\end{mainthm}

The first graph $G_3$ answers both of these questions. It has fewer vertices than Kochol's example and admits a polyhedral embedding in genus three. Together with Kochol's result, genus two is the only orientable case that remains open.

Adelson-Velskii and Titov \cite{adelson-titov}, and independently
Isaacs \cite{isaacs}, introduced the dot product of two cubic graphs
and proved that the dot product of two snarks is again a snark.
Thus, it is a useful way to construct new, larger snarks from
already known snarks. The graph $G_3$ is obtained from a Blanu\v{s}a snark
on 18 vertices by successive dot products with two copies of a snark on
20 vertices. The graph $G_4$ is then obtained from $G_3$ by
replacing one vertex by the Heawood graph minus a vertex.

Section~\ref{sec:idea} describes the dot product operation, the two graphs that we embed in place of the two snarks, and the lemma that joins their embeddings. Section~\ref{sec:search} reports the two computer searches that found the embeddings we use, and Section~\ref{sec:proof} constructs $G_3$ and $G_4$. The proof of Theorem~\ref{thm:main} does not depend on the searches.

\section{Polyhedral embeddings of dot products}\label{sec:idea}

Let $S$ and $Y$ be disjoint cubic graphs. Choose two
nonadjacent edges $a_1a_2$ and $b_1b_2$ of $S$ and an
edge $uv$ of $Y$. Let $u_1,u_2$ be the neighbors of $u$
other than $v$, and let $v_1,v_2$ be the neighbors of $v$
other than $u$. We delete the two chosen edges from $S$
and the vertices $u,v$, together with their incident edges,
from $Y$, and then add the four edges
$$
a_1u_1,\quad a_2u_2,\quad b_1v_1,\quad b_2v_2.
$$
The resulting cubic graph is called a \emph{dot product} of
$S$ and $Y$.

\begin{figure}[b]
\centering
\scalebox{.70}{%
\begin{tikzpicture}[x=1cm,y=1cm,line cap=round,line join=round,font=\small,
  wire/.style={draw=black!85,line width=.7pt},
  part/.style={fill=black!7,rounded corners=6pt},
  named/.style={circle,inner sep=0pt,minimum size=4.5mm,
    fill=white,draw=black!80}]

\foreach \mode/\offset in {0/0,1/6.3,2/12.6}{
  \begin{scope}[shift={(\offset,0)}]
    \fill[part] (-2.4,-1.5) rectangle (-.6,1.5);
    \fill[part] (.6,-1.5) rectangle (2.4,1.5);

    \foreach \k/\y in {a/1.05,b/.35,c/-.35,d/-1.05}{
      \coordinate (s\k) at (-1.75,\y);
      \draw[wire]
        (s\k)--(-2.2,{\y+.14})
        (s\k)--(-2.2,{\y-.14});
    }

    \foreach \k/\y in {1/1.05,2/.35,3/-.35,4/-1.05}{
      \coordinate (n\k) at (1.75,\y);
      \draw[wire]
        (n\k)--(2.2,{\y+.14})
        (n\k)--(2.2,{\y-.14});
    }

    \ifcase\mode
      \draw[proofB,line width=1.5pt]
        (sa)--(sb)
        (sc)--(sd);

      \coordinate (u) at (1.0,.7);
      \coordinate (v) at (1.0,-.7);

      \draw[wire]
        (u)--(n1)
        (u)--(n2)
        (v)--(n3)
        (v)--(n4);
      \draw[proofB,line width=1.5pt] (u)--(v);

      \node[named] at (u) {$u$};
      \node[named] at (v) {$v$};
      \node at (-1.5,-1.85) {$S$};
      \node at (1.5,-1.85) {$Y$};

    \or
      \foreach \k/\n in {a/1,b/2,c/3,d/4}
        \draw[proofA,line width=1.5pt] (s\k)--(n\n);

      \node at (0,-1.85) {a dot product of $S$ and $Y$};

    \or
      \coordinate (zp) at (-1.0,0);
      \coordinate (z) at (1.0,0);

      \foreach \k in {a,b,c,d}
        \draw[wire] (zp)--(s\k);
      \foreach \k in {1,2,3,4}
        \draw[wire] (z)--(n\k);

      \node[named] at (zp) {$z'$};
      \node[named] at (z) {$z$};
      \node at (-1.5,-1.85) {$S'$};
      \node at (1.5,-1.85) {$Y'$};
    \fi

    \foreach \k/\lab in {a/a_1,b/a_2,c/b_1,d/b_2}
      \node[named] at (s\k) {$\lab$};

    \foreach \k/\lab in {1/u_1,2/u_2,3/v_1,4/v_2}
      \node[named] at (n\k) {$\lab$};

  \end{scope}
}
\end{tikzpicture}%
}
\caption{The graphs $S$ and $Y$, a dot product of them,
and the graphs $S'$ and $Y'$. The dot product is obtained
from $S'-z'$ and $Y'-z$ by adding the four edges
$a_1u_1$, $a_2u_2$, $b_1v_1$, and $b_2v_2$.}
\label{fig:dot}
\end{figure}
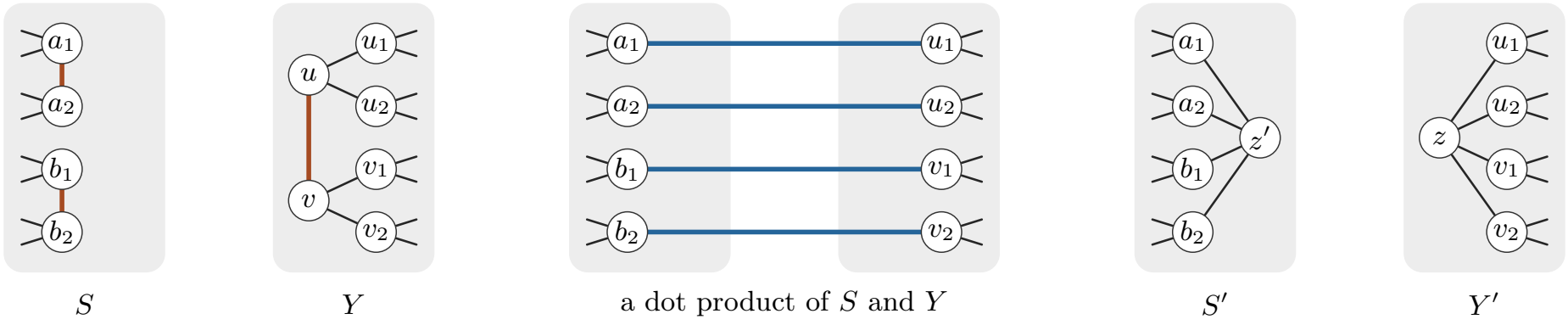

\begin{figure}[htbp]
\centering
\scalebox{.88}{%
\begin{tikzpicture}[x=.72cm,y=.72cm,line cap=round,line join=round,font=\small,
  wire/.style={draw=black!85,line width=.7pt},
  named/.style={circle,inner sep=0pt,minimum size=4.5mm,fill=white,draw=black!80}]
\foreach \cv/\na/\nb/\fc/\offset in {z/u/v/W/0,z'/a/b/F/6.3}{
  \begin{scope}[shift={(\offset,0)}]
    \foreach \r/\shade in {0/5,-90/12,180/5,90/12}{
      \begin{scope}[rotate=\r]
        \fill[black!\shade] (0,0)--(135:2.15) .. controls (-.75,2.5) and (.75,2.5) .. (45:2.15)--cycle;
      \end{scope}
    }
    \foreach \r in {0,-90,180,90}{
      \begin{scope}[rotate=\r]
        \draw[wire] (135:2.15) .. controls (-.75,2.5) and (.75,2.5) .. (45:2.15);
        \draw[wire] (0,0)--(135:2.15);
        \fill (-.561,2.173) circle (1.3pt) (.561,2.173) circle (1.3pt);
      \end{scope}
    }
    \foreach \lab/\ang/\anc in {\na_1/135/south east,\nb_1/45/south west,\na_2/-45/north west,\nb_2/-135/north east}{
      \fill (\ang:2.15) circle (1.7pt);
      \node[anchor=\anc,inner sep=1.5pt] at (\ang:2.2) {$\lab$};
    }
    \foreach \i/\ang in {1/90,2/0,3/-90,4/180} \node at (\ang:1.5) {$\fc_{\i}$};
    \node[named] at (0,0) {$\cv$};
  \end{scope}
}
\node at (0,-3.35) {in $K$};
\node at (6.3,-3.35) {in $L$};
\begin{scope}[shift={(13.4,0)}]
  \foreach \r/\shade in {0/5,-90/12,180/5,90/12}{
    \begin{scope}[rotate=\r]
      \fill[black!\shade] (135:2.15) .. controls (-.75,2.5) and (.75,2.5) .. (45:2.15)--(45:1) .. controls (.3,1.02) and (-.3,1.02) .. (135:1)--cycle;
    \end{scope}
  }
  \foreach \r in {0,-90,180,90}{
    \begin{scope}[rotate=\r]
      \draw[wire] (135:2.15) .. controls (-.75,2.5) and (.75,2.5) .. (45:2.15);
      \draw[wire] (135:1) .. controls (-.3,1.02) and (.3,1.02) .. (45:1);
      \draw[proofA,line width=1.5pt] (135:2.15)--(135:1);
      \fill (-.561,2.173) circle (1.3pt) (.561,2.173) circle (1.3pt) (0,.942) circle (1.3pt);
      \fill (135:2.15) circle (1.7pt) (135:1) circle (1.7pt);
    \end{scope}
  }
  \foreach \outlab/\inlab/\ang/\anc in {u_1/a_1/135/south east,v_1/b_1/45/south west,u_2/a_2/-45/north west,v_2/b_2/-135/north east}{
    \node[anchor=\anc,inner sep=1.5pt] at (\ang:2.2) {$\outlab$};
    \node at (\ang:.55) {$\inlab$};
  }
  \node[font=\footnotesize] at (90:1.62) {$W_1\cup F_1$};
  \node[font=\footnotesize] at (-90:1.62) {$W_3\cup F_3$};
  \node[font=\footnotesize,rotate=-90] at (0:1.6) {$W_2\cup F_2$};
  \node[font=\footnotesize,rotate=90] at (180:1.6) {$W_4\cup F_4$};
  \node at (0,-3.35) {after joining};
\end{scope}
\draw[->,semithick] (9.25,0)--(10.45,0);
\end{tikzpicture}%
}
\caption{The four faces at $z$ and the four faces at $z'$, and the four faces that replace them when the two surfaces are joined.}
\label{fig:faces}
\end{figure}
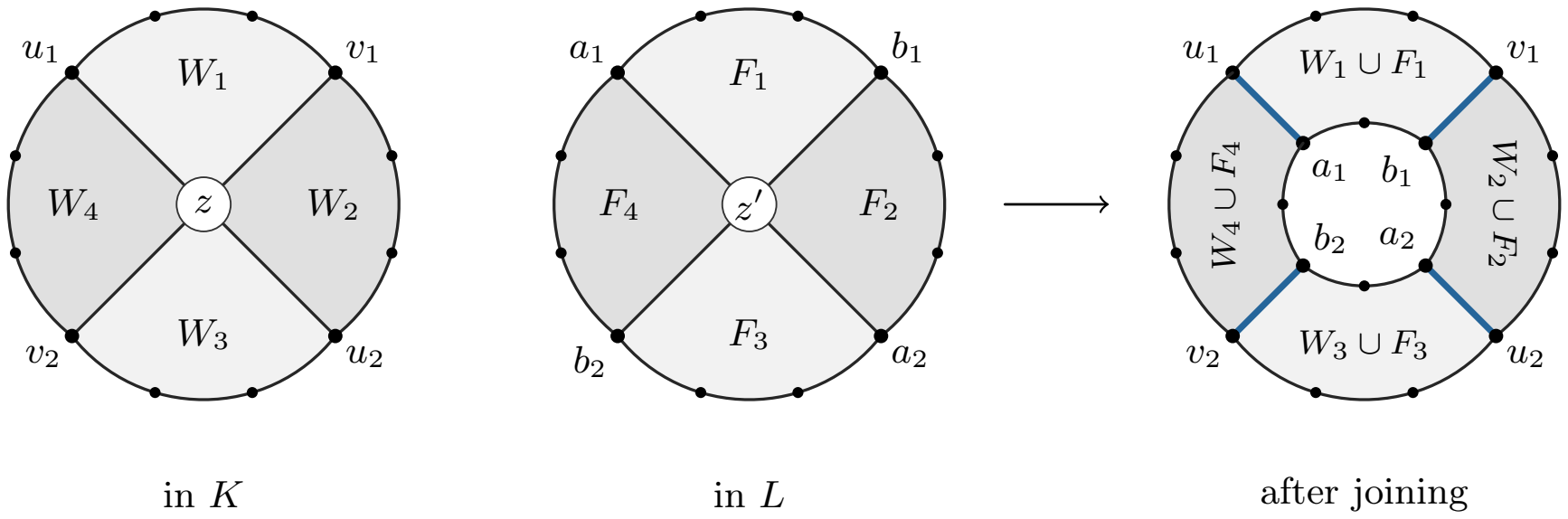

Let $Y'$ be the graph obtained from $Y$ by contracting the
edge $uv$ to a vertex $z$, and let $S'$ be the graph
obtained from $S$ by subdividing the edges $a_1a_2$ and
$b_1b_2$ and identifying the two new vertices to a vertex
$z'$. Both vertices $z$ and $z'$ have degree four. The neighbors of
$z$ are $u_1,u_2,v_1,v_2$, and the neighbors of $z'$ are
$a_1,a_2,b_1,b_2$.
We will construct an embedding of the dot product of $S$ and $Y$ using given embeddings of $S'$ and $Y'$ as in Figure~\ref{fig:dot}. We join embeddings of $S'$ and $Y'$ by removing small
disks around $z'$ and $z$ and connecting their boundary
circles by a tube. Joining the two surfaces changes only the faces at $z$ and the faces at $z'$, and each face at $z$ merges with one face at $z'$ as shown in Figure~\ref{fig:faces}. We want the embedding of the dot product to be polyhedral, so every face has to be bounded by a cycle, and two faces may share at most one edge. The first lemma gives conditions
under which the four prescribed pairs of edges can
be joined across the tube to give a polyhedral embedding
of the dot product.

\begin{lemma}\label{lem:join}
Let $K$ and $L$ be graphs embedded in orientable surfaces of genera $g$ and $g'$ so that every face is bounded by a cycle and two faces share at most one edge. Let $z$ and $z'$ be vertices of $K$ and $L$ with neighbors $u_1,v_1,u_2,v_2$ and $a_1,b_1,a_2,b_2$ in cyclic order. If two faces of $L$ at $z'$ with no common edge at $z'$ have no common edge at all, then the graph obtained from $K-z$ and $L-z'$ by adding the edges $a_1u_1$, $a_2u_2$, $b_1v_1$, $b_2v_2$ has such an embedding in the orientable surface of genus $g+g'$.
\end{lemma}
\begin{proof}
Let $W_1,\dots,W_4$ be the faces of $K$ at $z$ and let $F_1,\dots,F_4$ be the faces of $L$ at $z'$, labeled as in Figure~\ref{fig:faces}. We use the same letters for their boundary cycles. Since a cycle passes through a vertex at most once, the $W_i$ are distinct, as are the $F_i$.

Remove small open disks around $z$ and $z'$. The incident edges meet the two boundary circles in the cyclic orders $u_1,v_1,u_2,v_2$ and $a_1,b_1,a_2,b_2$, respectively. We can therefore join the circles by a tube and draw the four new edges along it without crossings. The resulting surface is orientable. For each $i$, the faces $W_i$ and $F_i$ merge into a single face $W_i\cup F_i$, bounded by the paths $W_i-z$ and $F_i-z'$ and the two new edges joining their ends. These paths lie in the disjoint graphs $K-z$ and $L-z'$, so this boundary is a cycle. All other faces retain their boundaries. The new embedding has two fewer vertices, four fewer edges and four fewer faces than the two original embeddings together, so its Euler characteristic is
\[
(2-2g)+(2-2g')-2=2-2(g+g').
\]
Thus the new surface has genus $g+g'$.

It remains to show that any two faces share at most one edge. This still holds for two unchanged faces. An unchanged face of $K$ shares with $W_i\cup F_i$ only those edges it shared with $W_i$, so at most one. The same argument applies to an unchanged face of $L$.

The only edge common to $W_1$ and $W_2$ was $zv_1$, and the only edge common to $F_1$ and $F_2$ was $z'b_1$. Hence $W_1\cup F_1$ and $W_2\cup F_2$ share only the new edge $b_1v_1$. The same argument applies to every pair of new faces sharing a new edge. Finally, $F_1$ and $F_3$ share no edge at $z'$, so by hypothesis they share no edge at all. Thus any edge common to $W_1\cup F_1$ and $W_3\cup F_3$ is common to $W_1$ and $W_3$, of which there is at most one. The same holds for $W_2\cup F_2$ and $W_4\cup F_4$.
\end{proof}

\begin{figure}[htbp]
\centering
\scalebox{.8}{%
\begin{tikzpicture}[x=1cm,y=1cm,line cap=round,line join=round,font=\small,
  wire/.style={draw=black!85,line width=.7pt},
  fromx/.style={draw=proofA,line width=1.3pt},
  fromy/.style={draw=proofB,line width=1.3pt},
  named/.style={circle,inner sep=0pt,minimum size=4.5mm,fill=white,draw=black!80}]
\foreach \mode/\offset in {0/0,1/3.3}{
  \begin{scope}[shift={(\offset,0)}]
    \ifnum\mode=0
      \draw[fromx] (0,0)--(135:1) (0,0)--(225:1);
      \draw[fromy] (0,0)--(45:1) (0,0)--(315:1);
    \else
      \draw[fromx] (0,0)--(135:1) (0,0)--(315:1);
      \draw[fromy] (0,0)--(45:1) (0,0)--(225:1);
    \fi
    \foreach \ang in {45,135,225,315} \fill (\ang:1) circle (1.7pt);
    \ifnum\mode=0
      \foreach \lab/\ang in {u_1/135,u_2/225,v_1/45,v_2/315} \node at (\ang:1.33) {$\lab$};
    \else
      \foreach \lab/\ang in {u_1/135,u_2/315,v_1/45,v_2/225} \node at (\ang:1.33) {$\lab$};
    \fi
    \node[named] at (0,0) {$z$};
    \draw[->,semithick] (0,-1.05)--(0,-1.5);
  \end{scope}
  \begin{scope}[shift={(\offset,-2.55)}]
    \coordinate (x) at (-.42,0);
    \coordinate (y) at (.42,0);
    \ifnum\mode=0
      \draw[fromx] (x)--(135:1) (x)--(225:1);
      \draw[fromy] (y)--(45:1) (y)--(315:1);
    \else
      \draw[fromx] (x)--(135:1) (x) .. controls (-.25,-.62) and (.3,-.66) .. (315:1);
      \draw[fromy] (y)--(45:1) (y) .. controls (.25,-.62) and (-.3,-.66) .. (225:1);
    \fi
    \draw[wire] (x)--(y);
    \foreach \ang in {45,135,225,315} \fill (\ang:1) circle (1.7pt);
    \ifnum\mode=0
      \foreach \lab/\ang in {u_1/135,u_2/225,v_1/45,v_2/315} \node at (\ang:1.33) {$\lab$};
    \else
      \foreach \lab/\ang in {u_1/135,u_2/315,v_1/45,v_2/225} \node at (\ang:1.33) {$\lab$};
    \fi
    \node[named] at (x) {$u$};
    \node[named] at (y) {$v$};
  \end{scope}
}
\foreach \mode/\offset/\ur/\lr/\ll in {0/7.5/c/d/b,1/10.8/c/b/d}{
  \begin{scope}[shift={(\offset,0)}]
    \coordinate (pa) at (135:1);
    \coordinate (p\ur) at (45:1);
    \coordinate (p\lr) at (315:1);
    \coordinate (p\ll) at (225:1);
    \draw[fromx] (0,0)--(pa) (0,0)--(pb);
    \draw[fromy] (0,0)--(pc) (0,0)--(pd);
    \foreach \k in {a,b,c,d} \fill (p\k) circle (1.7pt);
    \coordinate (la) at (135:1.33);
    \coordinate (l\ur) at (45:1.33);
    \coordinate (l\lr) at (315:1.33);
    \coordinate (l\ll) at (225:1.33);
    \foreach \k/\lab in {a/a_1,b/a_2,c/b_1,d/b_2} \node at (l\k) {$\lab$};
    \node[named] at (0,0) {$z'$};
    \draw[->,semithick] (0,-1.05)--(0,-1.5);
  \end{scope}
  \begin{scope}[shift={(\offset,-2.55)}]
    \coordinate (pa) at (135:1);
    \coordinate (p\ur) at (45:1);
    \coordinate (p\lr) at (315:1);
    \coordinate (p\ll) at (225:1);
    \ifnum\mode=0
      \draw[fromx] (pa) to[bend left=40] (pb);
      \draw[fromy] (pc) to[bend right=40] (pd);
    \else
      \draw[fromx] (pa)--(pb);
      \draw[fromy] (pc)--(pd);
    \fi
    \foreach \k in {a,b,c,d} \fill (p\k) circle (1.7pt);
    \coordinate (la) at (135:1.33);
    \coordinate (l\ur) at (45:1.33);
    \coordinate (l\lr) at (315:1.33);
    \coordinate (l\ll) at (225:1.33);
    \foreach \k/\lab in {a/a_1,b/a_2,c/b_1,d/b_2} \node at (l\k) {$\lab$};
  \end{scope}
}
\node[anchor=base] at (0,-4.1) {next to each other};
\node[anchor=base] at (3.3,-4.1) {alternating};
\node[anchor=base] at (7.5,-4.1) {next to each other};
\node[anchor=base] at (10.8,-4.1) {alternating};
\end{tikzpicture}%
}
\caption{The order of the four edges at $z$ and at $z'$. In the alternating order, splitting $z$ back into $u$ and $v$ or drawing back $a_1a_2$ and $b_1b_2$ makes two edges cross.}
\label{fig:orders}
\end{figure}
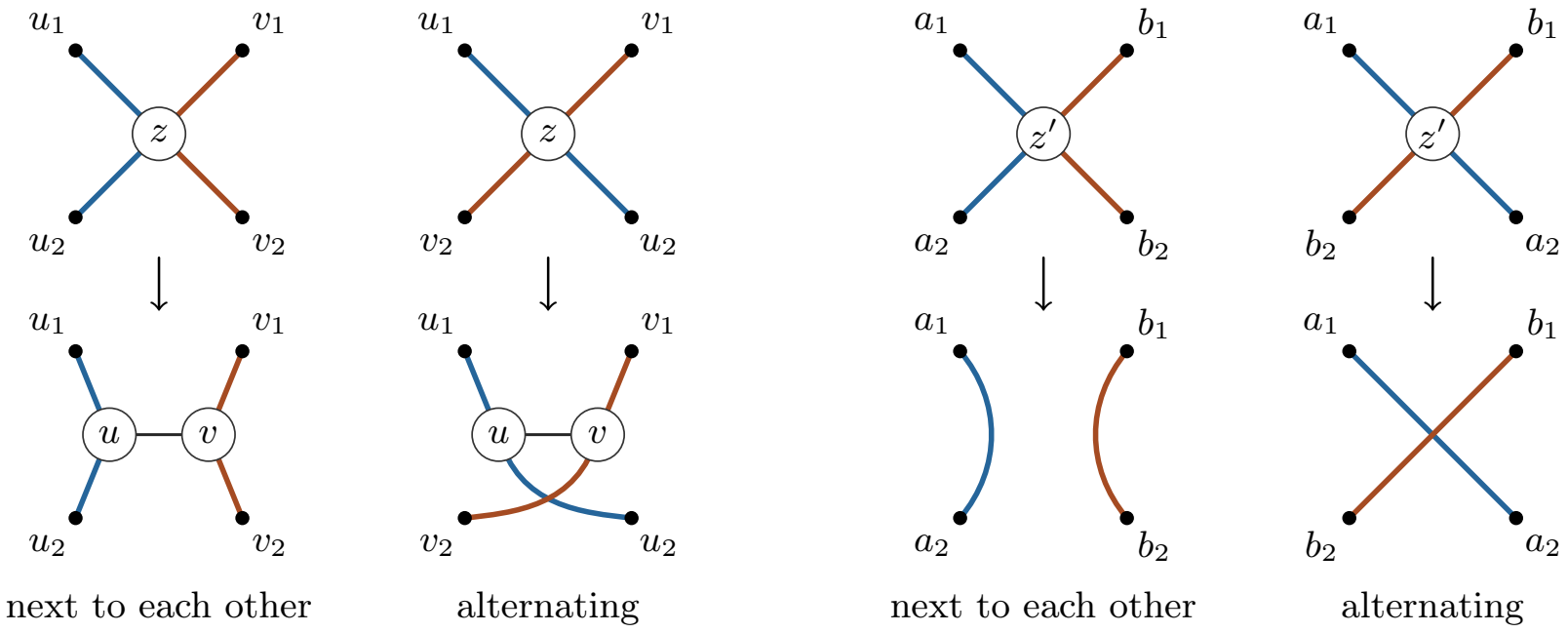

Up to reversal, there are three cyclic orders of the four edges at $z$. We call the order $u_1,v_1,u_2,v_2$, in which the two edges from $u$ alternate with the two edges from $v$, the \emph{alternating} order, and likewise for $a_1,b_1,a_2,b_2$ at $z'$ (see Figure~\ref{fig:orders}). Now let $x_1y_1,\dots,x_ky_k$ be pairwise disjoint edges of $Y$. By $k$ successive dot products of $Y$ with cubic graphs $S_1,\dots,S_k$ we mean a dot product $Y_1$ of $S_1$ and $Y$, then a dot product $Y_2$ of $S_2$ and $Y_1$, and so on, where the $i$th step deletes the vertices $x_i$ and $y_i$.

\begin{lemma}\label{lem:several}
Let $Y$ be a cubic graph with pairwise disjoint edges $x_1y_1,\dots,x_ky_k$, and let $Y'$ be obtained by contracting each $x_iy_i$ to a vertex $z_i$. For $i=1,\dots,k$, let $S_i$ be a cubic graph with two edges $e_i$ and $f_i$ that have no common end, and let $S_i'$ be obtained by subdividing $e_i$ and $f_i$ and identifying the two new vertices to a vertex $z_i'$. Suppose that $Y'$ is simple, and that $Y'$ and $S_1',\dots,S_k'$ have embeddings in orientable surfaces of genera $g_0,g_1,\dots,g_k$ in which every face is bounded by a cycle and two faces share at most one edge. Suppose also that, for each $i$, the order is alternating at both $z_i$ and $z_i'$ or at neither, and two faces at $z_i'$ with no common edge at $z_i'$ have no common edge at all. Then some graph obtained from $Y$ by $k$ successive dot products with $S_1,\dots,S_k$ has a polyhedral embedding in the orientable surface of genus $g_0+g_1+\dots+g_k$. If none of $Y,S_1,\dots,S_k$ has a Tait coloring, then neither does this graph.
\end{lemma}
\begin{proof}
Since $Y'$ is simple, the four neighbors of $z_1$ consist of two from $x_1$ and two from $y_1$. The cyclic orders at $z_1$ and $z_1'$ are either both alternating or both nonalternating. We can therefore label the neighbors in cyclic order so that Lemma~\ref{lem:join}, applied with $K=Y'$, $L=S_1'$, $z=z_1$ and $z'=z_1'$, joins the ends of $e_1$ to the two neighbors from $x_1$ and the ends of $f_1$ to the two neighbors from $y_1$. This gives an embedding in genus $g_0+g_1$ of a dot product $Y_1$ of $S_1$ and $Y$ with $x_2y_2,\dots,x_ky_k$ contracted. Every face is bounded by a cycle, and any two faces share at most one edge.

The cyclic orders at $z_2,\dots,z_k$ are unchanged, so we may apply Lemma~\ref{lem:join} at $z_2$ with $L=S_2'$ and continue in this way. After $k$ steps, we obtain an embedding of $Y_k$ in genus $g_0+g_1+\dots+g_k$ with the same two properties.

Since $Y_k$ is cubic, this embedding is polyhedral. Indeed, each facial cycle uses two of the three edges incident with each of its vertices. Thus two faces with a common vertex share an edge at that vertex. Since they share at most one edge, every common vertex must be an endpoint of that edge. Their boundaries are therefore either disjoint or intersect in a single edge with its endpoints. The last statement follows by applying the theorem of Isaacs \cite{isaacs} $k$ times.
\end{proof}

We join the two surfaces in the same way as Mohar and Vodopivec in the proof of \cite[Theorem~3.2]{mv}. They proved that if $S$ and $Y$ have polyhedral embeddings in orientable surfaces of genera $g$ and $g'$, and the dual of the embedding of $S$ is not a complete graph, then some dot product of $S$ and $Y$ has a polyhedral embedding in the orientable surface of genus $g+g'$. Their theorem cannot be applied to the Blanu\v{s}a snark $B$ or to $Sn_7$, which have no such embeddings by \cite[Theorem~6.1]{mv}. Lemma~\ref{lem:join} requires embeddings only of $Y'$ and $S'$, not of $Y$ and $S$.

\section{The two computer searches}\label{sec:search}
We used an adapted version of PAGE \cite{page} to search for embeddings of $S'$ and $Y'$ that satisfy the hypotheses of Lemma~\ref{lem:several}. To keep the searches small, we took for $S$ the nine snarks on at most 20 vertices that have girth at least five and are cyclically 4-edge-connected \cite{orbanic}. Here a cubic graph is \emph{cyclically 4-edge-connected} if no set of fewer than four edges separates two cycles.

The search for $S'$ proceeds as follows. For each of the nine snarks $S$,
\begin{enumerate}
\item for each pair of edges $e$ and $f$ of $S$ with no common end, form $S'$ by subdividing $e$ and $f$ and identifying the two new vertices to a vertex $z'$,
\item for each of the three orders at $z'$, check whether $S'$ has an embedding in the torus with this order at $z'$ in which every face is bounded by a cycle and two faces share at most one edge,
\item for each pair with such an embedding, check whether the faces at $z'$ of such an embedding also satisfy the condition of Lemma~\ref{lem:join}.
\end{enumerate}
The nine snarks have 2,919 pairs of edges with no common end. Eight pairs have an embedding as in the second step. All eight are in snarks on 20 vertices, and all eight are in the alternating order. For five of the eight, the faces at $z'$ also satisfy the condition of Lemma~\ref{lem:join}. Two of these five are in the snark $Sn_7$ of Orbani\'c et al.

Since all eight are in the alternating order, the order at each vertex of $Y'$ of degree four has to be alternating as well. The search for $Y'$ proceeds as follows. For $k=1,2,\dots$,
\begin{enumerate}
\item for each set of $k$ pairwise disjoint edges of the Petersen graph or of the Blanu\v{s}a snark $B$ in Section~\ref{sec:proof}, form $Y'$ by contracting these edges to vertices $z_1,\dots,z_k$, as Lemma~\ref{lem:several} allows,
\item check whether $Y'$ has an embedding in the sphere or in the torus in which every face is bounded by a cycle, two faces share at most one edge, and the order at each $z_i$ is alternating,
\item stop if such an embedding exists for some set.
\end{enumerate}
For the Petersen graph there is no such embedding for $k=1$ and $k=2$. It has 145 sets of three pairwise disjoint edges, and for 20 of them $Y'$ has such an embedding in the sphere. For $B$ there is no such embedding for $k=1$. It has 297 sets of two pairwise disjoint edges, and for two of them $Y'$ has such an embedding in the torus. We use one of them in the next section.

\section{The graphs \texorpdfstring{$G_3$}{G3} and \texorpdfstring{$G_4$}{G4}}\label{sec:proof}
\begin{figure}[htbp]
\centering
\scalebox{.85}{%
\begin{tikzpicture}[x=1.02cm,y=1.25cm,line cap=round,line join=round,font=\small,
  wire/.style={draw=black!85,line width=.7pt,preaction={draw=white,line width=2.6pt}},
  exposed/.style={circle,inner sep=0pt,minimum size=5.4mm,fill=white,draw=black!80}]
\foreach \mode/\offset in {0/0,1/8.40}{
  \begin{scope}[shift={(\offset,0)}]
  \coordinate (sn1) at (-2.600,1.100);
  \coordinate (sn2) at (-2.600,-1.100);
  \coordinate (sn3) at (-1.310,0.970);
  \coordinate (sn4) at (-1.036,-0.707);
  \coordinate (sn5) at (-0.819,0.158);
  \coordinate (sn6) at (-0.275,-0.068);
  \coordinate (sn7) at (-0.702,-0.339);
  \coordinate (sn8) at (-1.280,0.384);
  \coordinate (sn9) at (-0.880,0.669);
  \coordinate (sn10) at (-0.208,0.878);
  \coordinate (sn11) at (0.298,0.412);
  \coordinate (sn12) at (-0.393,0.425);
  \coordinate (sn13) at (1.080,0.802);
  \coordinate (sn14) at (1.521,0.587);
  \coordinate (sn15) at (1.394,-0.040);
  \coordinate (sn16) at (0.971,0.226);
  \coordinate (sn17) at (0.985,-0.798);
  \coordinate (sn18) at (2.600,1.100);
  \coordinate (sn19) at (0.973,-0.279);
  \coordinate (sn20) at (2.600,-1.100);
  \foreach \u/\v in {1/3,1/7,2/4,2/8,3/9,3/10,4/5,4/17,5/6,5/9,6/7,6/11,7/19,8/9,8/12,10/12,10/13,11/12,11/14,13/16,13/18,14/15,14/18,15/16,15/17,16/19,17/20,19/20}
    \draw[wire] (sn\u)--(sn\v);
  \ifnum\mode=0
    \draw[proofB,line width=1.8pt] (sn1)--(sn2) (sn18)--(sn20);
  \fi
  \foreach \id in {3,4,5,6,7,8,9,10,11,12,13,14,15,16,17,19}
    \fill (sn\id) circle (1.7pt);
  \foreach \id/\letter in {1/a_1,2/a_2,18/b_1,20/b_2}
    \node[exposed] at (sn\id) {$\letter$};
  \ifnum\mode=0 \node at (0,-1.56) {$Sn_7$};
  \else \node at (0,-1.56) {$X$};\fi
  \end{scope}
}
\draw[->,semithick] (3.13,0)--(5.27,0) node[midway,above=2pt]{delete $a_1a_2,b_1b_2$};
\end{tikzpicture}%
}
\caption{The snark $Sn_7$ and the graph $X=Sn_7-\{a_1a_2,b_1b_2\}$.}
\label{fig:block}
\end{figure}
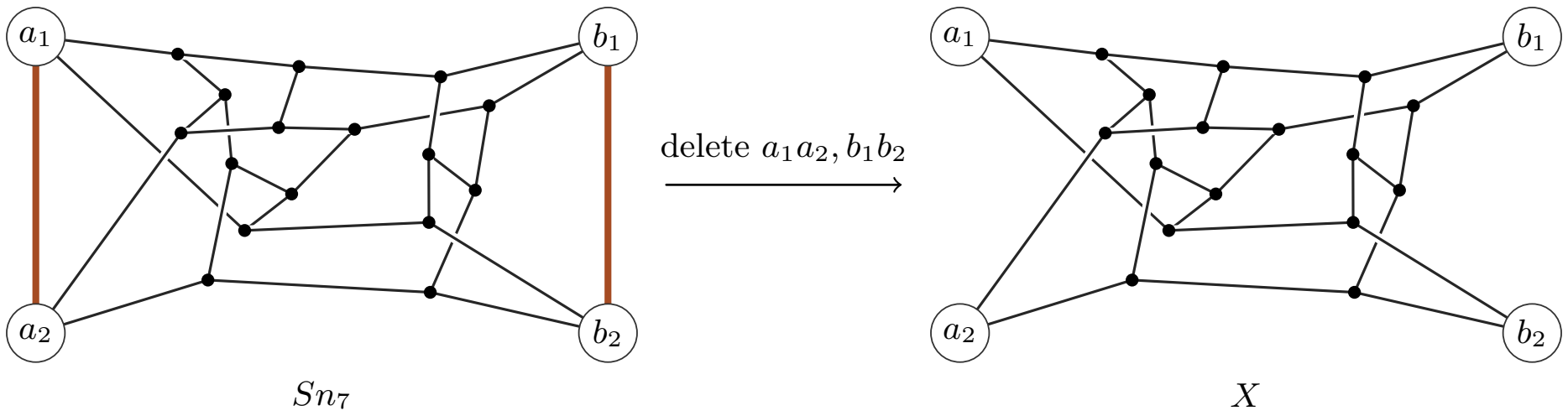

We begin with the 20-vertex snark $Sn_7$ in Figure~20 of Orbani\'c et al.\ \cite{orbanic}. Write $a_1,a_2,b_1,b_2$ for the vertices numbered $1,2,18,20$, respectively, and let $X=Sn_7-\{a_1a_2,b_1b_2\}$ (Figure~\ref{fig:block}). Then $S'$ is the graph obtained from $X$ by adding a new vertex $z'$ joined to $a_1,a_2,b_1,b_2$.

\begin{figure}[htbp]
\centering
\scalebox{.80}{%
\begin{tikzpicture}[x=6.40cm,y=6.40cm,line cap=round,line join=round,font=\small,
  wire/.style={draw=black!85,line width=.7pt},
  fromx/.style={draw=proofA,line width=1.3pt},
  fromy/.style={draw=proofB,line width=1.3pt},
  named/.style={circle,inner sep=0pt,minimum size=4.5mm,fill=white,draw=black!80}]
\begin{scope}
\clip (0,0) rectangle (1,1);
\draw[wire] (0.9100,0.1900)--(0.8100,0.0900);
\draw[wire] (0.9100,0.1900)--(0.8048,0.3952);
\draw[wire] (-0.0900,0.1900)--(0.1152,0.0848);
\draw[wire] (0.9100,0.1900)--(1.1152,0.0848);
\draw[wire] (0.5884,0.6616)--(0.3816,0.8684);
\draw[wire] (0.5884,0.6616)--(0.5238,0.4762);
\draw[fromy] (0.5884,0.6616)--(0.8600,0.6400);
\draw[wire] (0.1316,0.6184)--(0.3384,0.4116);
\draw[wire] (0.1316,0.6184)--(0.1962,0.8038);
\draw[fromy] (0.1316,0.6184)--(-0.1400,0.6400);
\draw[fromy] (1.1316,0.6184)--(0.8600,0.6400);
\draw[wire] (0.6445,0.3555)--(0.8048,0.3952);
\draw[wire] (0.6445,0.3555)--(0.5238,0.4762);
\draw[wire] (0.6445,0.3555)--(0.6048,0.1952);
\draw[wire] (0.0755,-0.0755)--(0.1152,0.0848);
\draw[wire] (0.0755,0.9245)--(0.1152,1.0848);
\draw[wire] (0.0755,0.9245)--(-0.0848,0.8848);
\draw[wire] (1.0755,0.9245)--(0.9152,0.8848);
\draw[wire] (0.0755,0.9245)--(0.1962,0.8038);
\draw[wire] (0.8100,0.0900)--(0.9152,-0.1152);
\draw[wire] (0.8100,1.0900)--(0.9152,0.8848);
\draw[wire] (0.8100,0.0900)--(0.6048,0.1952);
\draw[wire] (0.3816,0.8684)--(0.1962,0.8038);
\draw[fromy] (0.3816,-0.1316)--(0.3600,0.1400);
\draw[fromy] (0.3816,0.8684)--(0.3600,1.1400);
\draw[wire] (0.3384,0.4116)--(0.5238,0.4762);
\draw[fromy] (0.3384,0.4116)--(0.3600,0.1400);
\draw[fromx] (0.8048,0.3952)--(0.8600,0.6400);
\draw[fromx] (0.1152,0.0848)--(0.3600,0.1400);
\draw[fromx] (0.9152,0.8848)--(0.8600,0.6400);
\draw[fromx] (0.6048,0.1952)--(0.3600,0.1400);
\end{scope}
\draw[black!55,line width=.6pt] (0,0) rectangle (1,1);
\foreach \y in {0,1} \draw[black!55,line width=.6pt,-stealth] (.45,\y)--(.53,\y);
\foreach \x in {0,1} \draw[black!55,line width=.6pt,-stealth] (\x,.43)--(\x,.5);
\foreach \x in {0,1} \draw[black!55,line width=.6pt,-stealth] (\x,.47)--(\x,.54);
\node[named] at (0.9100,0.1900) {$0$};
\node[named] at (0.5884,0.6616) {$1$};
\node[named] at (0.1316,0.6184) {$2$};
\node[named] at (0.6445,0.3555) {$4$};
\node[named] at (0.0755,0.9245) {$5$};
\node[named] at (0.8100,0.0900) {$7$};
\node[named] at (0.3816,0.8684) {$8$};
\node[named] at (0.3384,0.4116) {$9$};
\node[named] at (0.8048,0.3952) {$10$};
\node[named] at (0.1152,0.0848) {$11$};
\node[named] at (0.9152,0.8848) {$12$};
\node[named] at (0.1962,0.8038) {$14$};
\node[named] at (0.5238,0.4762) {$15$};
\node[named] at (0.6048,0.1952) {$17$};
\node[named] at (0.8600,0.6400) {$z_1$};
\node[named] at (0.3600,0.1400) {$z_2$};
\end{tikzpicture}%
}
\caption{The graph $Y'$ in the torus, with opposite sides of the square identified. The blue edges at $z_1$ and $z_2$ come from $3$ and $6$ and the orange edges from $13$ and $16$, so both orders are alternating.}
\label{fig:bprime}
\end{figure}
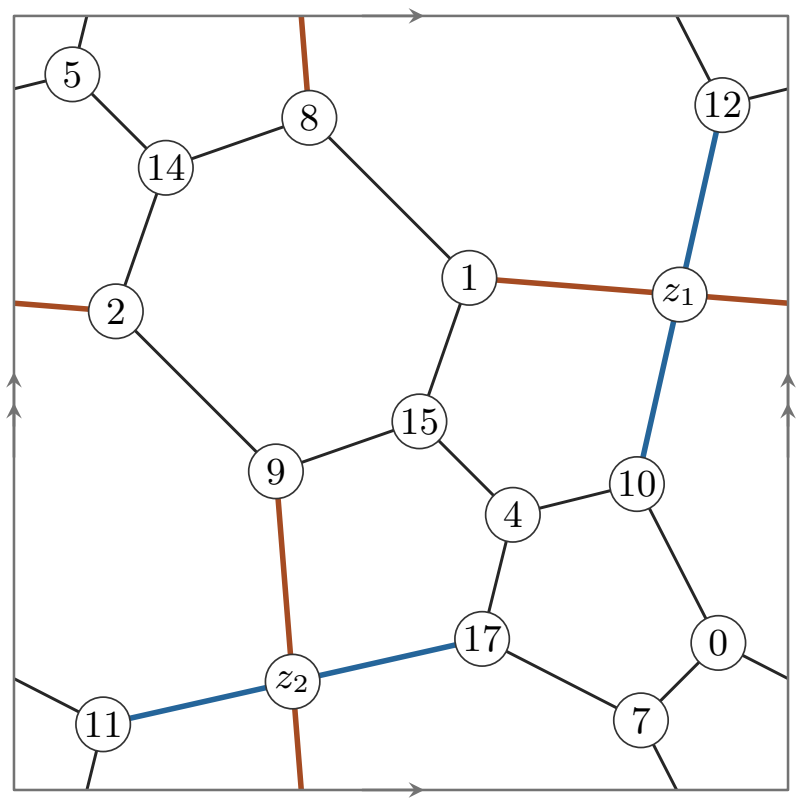

Now let $B$ be the Blanu\v{s}a snark on 18 vertices with graph6 code
$$\texttt{Q???C@?GCoOoDO[?CcAO\_?k?J??},$$
with its vertices numbered $0,\dots,17$ in the order of the code. Contract the edges $\{3,13\}$ and $\{6,16\}$, and let $Y'$ be the graph obtained. It is simple, because $B$ has girth five. Figure~\ref{fig:bprime} shows $Y'$ drawn in the torus, with the alternating order at each of its two new vertices. It has nine faces, each is bounded by a cycle, and no two share more than one edge.

Apply Lemma~\ref{lem:several} with $Y=B$, with the two contracted edges, and with $S_1=S_2=Sn_7$, $e_i=a_1a_2$ and $f_i=b_1b_2$, using the embedding of $Y'$ in the torus and two copies of the embedding of $S'$ in the torus found in Section~\ref{sec:search}. We obtain a graph $G_3$, formed from $B$ by two successive dot products with $Sn_7$, that has a polyhedral embedding in the orientable surface of genus $1+1+1=3$. Neither $B$ nor $Sn_7$ has a Tait coloring, so $G_3$ has none. In Figure~\ref{fig:paired3}, the vertices $1,\dots,14$ of $G_3$ come from $B$, and $15,\dots,34$ and $35,\dots,54$ are the two copies of $X$, in the order of the vertex numbers of $Sn_7$.

For constructing the genus four counterexample we use the star product operation of Mohar and Vodopivec \cite{mv}. Let $G$ and $H$ be cubic graphs, let $v$ be a vertex of $G$, and let $h$ be a vertex of $H$. Delete $v$ and $h$, and join the three neighbors of $v$ to the three neighbors of $h$ by three edges with no common ends. The cubic graph obtained is called a \emph{star product} of $G$ and $H$.

\begin{lemma}[{\cite[Lemma~11]{btv}}]\label{lem:star}
Let $G$ and $H$ be cubic graphs with polyhedral embeddings in the orientable surfaces of genera $g$ and $g'$. Then every star product of $G$ and $H$ has a polyhedral embedding in the orientable surface of genus $g+g'$.
\end{lemma}
\begin{lemma}[{\cite[Section~3]{mv}}]\label{lem:starcolor}
A star product of two cubic graphs $G$ and $H$ has a Tait coloring if and only if both $G$ and $H$ have one.
\end{lemma}

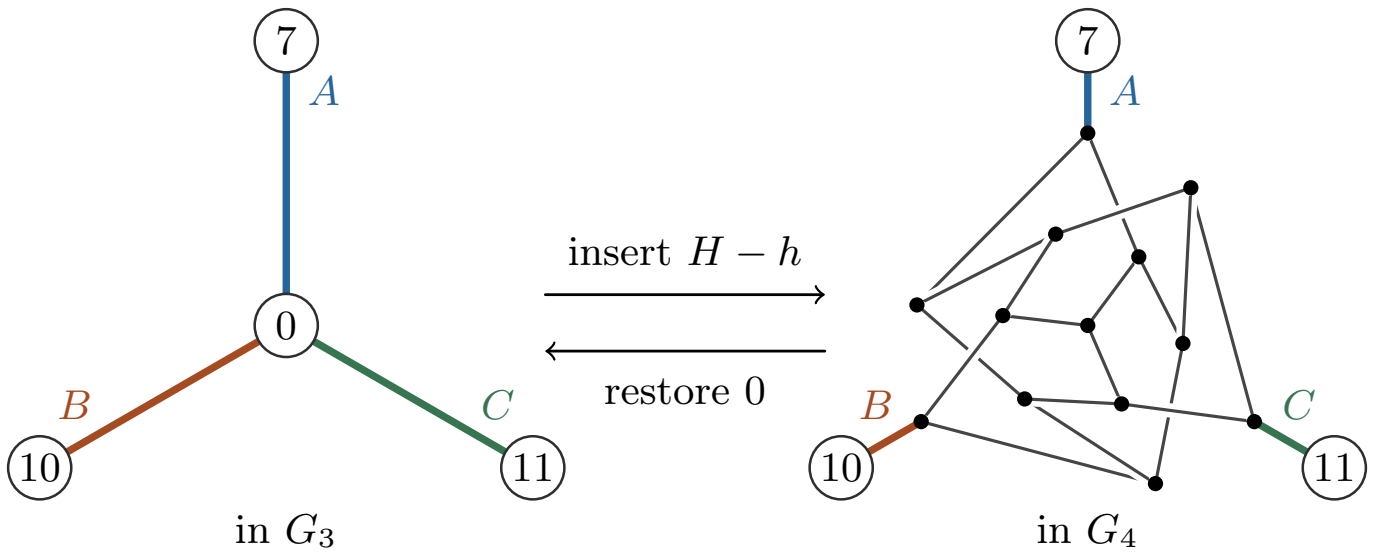
\begin{figure}[htbp]
\centering
\begingroup
\definecolor{cutA}{HTML}{25659A}
\definecolor{cutB}{HTML}{A54B22}
\definecolor{cutC}{HTML}{377450}
\scalebox{.87}{%
\begin{tikzpicture}[x=.975cm,y=.975cm,font=\small,line cap=round,line join=round,
    join interior/.style={draw=black!73,line width=.68pt,
      preaction={draw=white,line width=3.1pt}},
    join port/.style={circle,draw=black!82,fill=white,line width=.55pt,
      inner sep=0pt,minimum size=4.8mm}]
  \begin{scope}[xshift=6.25*.975cm]
  \foreach \k/\x/\y in {0/0/0,1/.742/-.140,2/-.250/.712,3/-.492/-.573,
      4/.398/.535,5/-.662/.077,6/.264/-.612,7/-1.332/.160,8/.528/-1.233,
      9/.804/1.074,10/0/1.5,11/-1.299/-.75,12/1.299/-.75}
    \coordinate (h\k) at (\x,\y);
  \foreach \u/\v in {0/4,4/1,4/10,10/7,7/2,7/3,0/5,5/2,5/11,
      11/8,8/3,8/1,0/6,6/3,6/12,12/9,9/1,9/2}
    \draw[join interior] (h\u)--(h\v);
  \foreach \ang/\k/\shade in {90/10/cutA,210/11/cutB,330/12/cutC}
    \draw[\shade,line width=1.6pt] (\ang:2.22)--(h\k);
  \foreach \k in {0,...,12} \fill (h\k) circle (1.65pt);
  \end{scope}
  \begin{scope}
    \foreach \ang/\shade in {90/cutA,210/cutB,330/cutC}
      \draw[\shade,line width=1.6pt] (\ang:2.22)--(0,0);
    \node[join port] at (0,0) {$0$};
  \end{scope}
  \foreach \offset in {0,6.25}{
    \begin{scope}[xshift=\offset*.975cm]
      \foreach \ang/\v in {90/7,210/10,330/11}
        \node[join port] at (\ang:2.22) {$\v$};
      \node[text=cutA,anchor=west] at (.04,1.83) {$A$};
      \node[text=cutB,anchor=south] at (-1.65,-.86) {$B$};
      \node[text=cutC,anchor=south] at (1.65,-.86) {$C$};
    \end{scope}
  }
  \draw[->,semithick] (2.02,.24)--(4.20,.24)
      node[midway,above=2pt] {insert $H-h$};
  \draw[<-,semithick] (2.02,-.2)--(4.20,-.2)
      node[midway,below=2pt] {restore $0$};
  \node at (0,-1.6) {in $G_3$};
  \node at (6.25,-1.6) {in $G_4$};
\end{tikzpicture}%
}
\endgroup
\caption{Replacing vertex $0$ by $H-h$.}
\label{fig:join}
\end{figure}

We use the Heawood graph $H$. It is the dual of the triangulation of the torus by $K_7$, so it has a polyhedral embedding in the torus. We construct $G_4$ as the star product of $G_3$ and $H$ at vertex $0$ of $G_3$ (vertex $1$ in Figure~\ref{fig:paired3}) and a vertex $h$ of $H$, with their neighbors joined as shown in Figure~\ref{fig:join}. By Lemmas~\ref{lem:star} and~\ref{lem:starcolor}, $G_4$ has a polyhedral embedding in the orientable surface of genus four and no Tait coloring. It has $53+13=66$ vertices.

\begin{proof}[Proof of Theorem~\ref{thm:main}]
We have shown that $G_3$ and $G_4$ have no Tait coloring and that they have polyhedral embeddings in the orientable surfaces of genera three and four. The graph $G_3$ has $54$ vertices and $G_4$ has 66. Figures~\ref{fig:paired3} and~\ref{fig:paired4} show the two embeddings, with the vertices placed as in the output of Brinkmann's \texttt{planar\_draw} \cite{brinkmann-draw}. In both figures the darts of each color form one facial walk, so one can check directly that every face is bounded by a cycle and that two faces share at most one edge. By Lemmas~\ref{lem:several} and~\ref{lem:star}, the surfaces have genus three and four.
\end{proof}
Section~\ref{sec:genus} shows that these embeddings are of minimum genus.

\section{Further remarks}\label{sec:remarks}
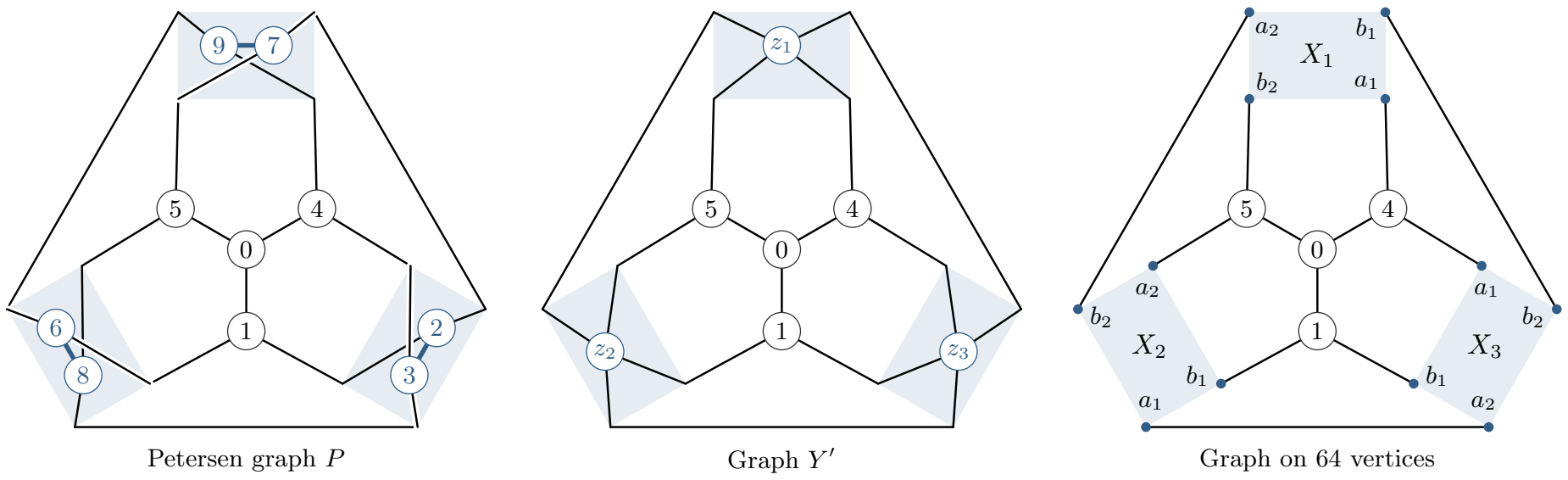
\begin{figure}[htbp]
\centering
\begingroup
\definecolor{pairblue}{HTML}{315E87}
\scalebox{.62}{%
\begin{tikzpicture}[x=1.07cm,y=1.07cm,line join=round,line cap=round,
  wire/.style={line width=.75pt}, oldvertex/.style={circle,draw=black!80,
    fill=white,minimum size=4.7mm,inner sep=0pt,font=\small},
  pairvertex/.style={oldvertex,draw=pairblue,text=pairblue},
  portlabel/.style={font=\small,inner sep=0pt}]
\foreach \mode/\offset in {0/0,2/6.3,1/12.6}{
  \begin{scope}[shift={(\offset,0)}]
    \coordinate (h1) at (90:2.28);
    \coordinate (h2) at (210:2.28);
    \coordinate (h3) at (330:2.28);
    \coordinate (p0) at (0,0);
    \coordinate (p1) at (270:.96);
    \coordinate (p4) at (30:.96);
    \coordinate (p5) at (150:.96);
    \foreach \i/\angle/\tl/\bl/\br/\tr in
        {1/0/b/d/a/c,2/120/a/c/b/d,3/240/d/a/c/b}{
      \begin{scope}[shift={(h\i)},rotate=\angle]
        \fill[pairblue!12] (-.80,-.51) rectangle (.80,.51);
        \foreach \k/\X/\Y in {\tl/-.80/.51,\bl/-.80/-.51,\br/.80/-.51,\tr/.80/.51}{
          \coordinate (port\i\k) at (\X,\Y);
          \coordinate (letter\i\k) at ({.73*\X},{.62*\Y});
        }
        \coordinate (leftpair\i) at (-.32,.12);
        \coordinate (rightpair\i) at (.32,.12);
        \coordinate (midpair\i) at (0,.12);
      \end{scope}
    }
    \draw[wire] (p0)--(p1) (p0)--(p4) (p0)--(p5);
    \draw[wire] (port1a)--(p4)--(port3a)
                (port1d)--(p5)--(port2b)
                (port2c)--(p1)--(port3c);
    \draw[wire] (port1b)--(port2d) (port1c)--(port3d) (port2a)--(port3b);
    \foreach \v in {0,1,4,5} \node[oldvertex] at (p\v) {$\v$};
    \ifnum\mode=0
      \foreach \i/\l/\r/\tl/\bl/\br/\tr in
          {1/9/7/b/d/a/c,2/8/6/a/c/b/d,3/2/3/d/a/c/b}{
        \draw[wire] (port\i\tl)--(leftpair\i)--(port\i\br);
        \draw[wire,preaction={draw=white,line width=2.8pt}]
          (port\i\tr)--(rightpair\i)--(port\i\bl);
        \draw[pairblue,line width=1.65pt] (leftpair\i)--(rightpair\i);
        \node[pairvertex] at (leftpair\i) {$\l$};
        \node[pairvertex] at (rightpair\i) {$\r$};
      }
      \node[font=\small] at (0,-2.48) {Petersen graph $P$};
    \else\ifnum\mode=2
      \foreach \i in {1,2,3}{
        \foreach \k in {a,b,c,d} \draw[wire] (midpair\i)--(port\i\k);
        \node[pairvertex] at (midpair\i) {$z_{\i}$};
      }
      \node[font=\small] at (0,-2.48) {Graph $Y'$};
    \else
      \foreach \i in {1,2,3}{
        \node at (h\i) {$X_{\i}$};
        \foreach \k/\lab in {a/a_1,b/a_2,c/b_1,d/b_2}{
          \fill[pairblue] (port\i\k) circle (1.75pt);
          \node[portlabel] at (letter\i\k) {$\lab$};
        }
      }
      \node[font=\small] at (0,-2.48) {Graph on 64 vertices};
    \fi\fi
  \end{scope}
}
\end{tikzpicture}%
}
\endgroup
\caption{The Petersen graph $P$ with three pairs of adjacent vertices shaded. Contracting the edge in each pair yields $Y'$, and replacing each pair by a copy of $X$ gives a graph on 64 vertices.}
\label{fig:whole}
\end{figure}

We also found a second counterexample for both genus three and four. Let $P$ be the Petersen graph, drawn on the left in Figure~\ref{fig:whole} with three pairs of adjacent vertices shaded. Contract the edge between the two vertices of each shaded pair, and let $Y'$ be the graph obtained. It is simple, because $P$ has girth five. The middle of Figure~\ref{fig:whole} shows $Y'$ drawn in the plane, with the alternating order at each of its three new vertices. It has seven faces, each is bounded by a cycle, and no two share more than one edge.

Apply Lemma~\ref{lem:several} with $Y=P$, with the three contracted edges, and with $S_1=S_2=S_3=Sn_7$, $e_i=a_1a_2$ and $f_i=b_1b_2$, using the embedding of $Y'$ in the sphere and three copies of the embedding of $S'$ in the torus found in Section~\ref{sec:search}. We obtain a graph on 64 vertices, formed from $P$ by three successive dot products with $Sn_7$, that has a polyhedral embedding in the orientable surface of genus $0+1+1+1=3$. Neither $P$ nor $Sn_7$ has a Tait coloring, so this graph has none. It is drawn on the right in Figure~\ref{fig:whole}, where each shaded pair of vertices of $P$ is replaced by a copy of $X$. A star product of this graph with the Heawood graph then gives a counterexample on 76 vertices in genus four.

The construction of $G_4$ can be repeated. Starting from $G_3$ and using $g-3$ copies of the Heawood graph, Lemmas~\ref{lem:star} and~\ref{lem:starcolor} give a cubic graph on $54+12(g-3)$ vertices with a polyhedral embedding in the orientable surface of genus $g$ and no Tait coloring, for every $g\geq 3$. 

The smallest number of vertices of a counterexample to Gr\"unbaum's conjecture is not yet known. A counterexample with the fewest vertices must be cyclically 4-edge-connected. Indeed, a graph with a polyhedral embedding is 3-connected \cite[Proposition~1.1]{mv}, and if three edges of the counterexample separated two cycles, then by \cite[Lemma~10]{btv} it would be a star product of two smaller cubic graphs with polyhedral embeddings in orientable surfaces, and by Lemma~\ref{lem:starcolor} one of the two would have no Tait coloring. Brinkmann, Tucker and Van Cleemput \cite[Section~3.1]{btv} found no polyhedral embedding among the cyclically 4-edge-connected cubic graphs with no Tait coloring on at most 36 vertices. Thus, the smallest counterexample has at least 38 and at most 54 vertices.

Consider the open genus two case of Gr\"unbaum's conjecture. If Lemma~\ref{lem:several}, applied to snarks $Y,S_1,\dots,S_k$, were to give a counterexample in genus two, then $g_0+g_1+\dots+g_k=2$. No $S_i'$ has an embedding in the sphere. Indeed, from such an embedding we obtain a drawing of $S_i$ in the plane with at most one crossing, by drawing the two subdivided edges back through $z_i'$ (see Figure~\ref{fig:orders}), and a bridgeless cubic graph with such a drawing has a Tait coloring, by the Four Color Theorem if there is no crossing and by a theorem of Jaeger \cite{jaeger} if there is one. In the same way, if $k=1$, then $Y'$ has no embedding in the sphere. Hence $g_1,\dots,g_k\geq 1$, and $g_0\geq 1$ if $k=1$. Since the genera add up to two, either $k=1$ and $Y'$ and $S_1'$ are embedded in the torus, or $k=2$ and $Y'$ is embedded in the sphere and $S_1'$ and $S_2'$ in the torus. By the searches in Section~\ref{sec:search}, neither case occurs when $Y$ is the Petersen graph or $B$ and $S_1,\dots,S_k$ are among the nine snarks used there. We conjecture that neither case occurs for any snarks $Y,S_1,\dots,S_k$.

\section{The genus of \texorpdfstring{$G_3$}{G3} and \texorpdfstring{$G_4$}{G4}}\label{sec:genus}
The embeddings in Figures~\ref{fig:paired3} and~\ref{fig:paired4} are of minimum genus. By Brinkmann's \texttt{multi\_genus} \cite{brinkmann-genus}, $G_3$ and $G_4$ have genus three and four, respectively. The supplement at \url{https://austinulrigg.com/post-grunbaum.html} gives the facial cycles and verifies polyhedrality for the embeddings of $G_3$ and $G_4$ and of the two graphs in Section~\ref{sec:remarks}, and has interactive 3D models of $G_3$ and $G_4$.

\begingroup
\let\origtikzpicture\tikzpicture
\let\endorigtikzpicture\endtikzpicture
\renewenvironment{tikzpicture}{\setbox0=\hbox\bgroup\origtikzpicture}{\endorigtikzpicture\egroup\ifdim\wd0>\linewidth\resizebox{\linewidth}{!}{\box0}\else\box0\fi}
\input{fig-embeddings-final}
\endgroup
\clearpage

\paragraph{Declaration of AI use.}
The author used Claude Opus 5.5 (Anthropic) to help write the code for the searches in Section~\ref{sec:search}, prepare the supplementary repository, and create the figures/images, some from the author's hand-drawn sketches. Claude was also used intermittently to help review the literature and identify and format references. The author completed and checked all proofs and takes full responsibility for the paper, including its results, computations, figures and references.

\end{document}